\documentclass[a4paper,fleqn]{cas-sc}
\ExplSyntaxOn
\cs_set:Npn \__first_footerline: { \group_begin: \small \sffamily \__short_authors: \group_end: }
\ExplSyntaxOff
\usepackage[T1]{fontenc}
\usepackage[numbers]{natbib}
\hypersetup{hidelinks}
\newtheorem{theorem}{Theorem}[section]
\newtheorem{proposition}[theorem]{Proposition}
\newtheorem{lemma}[theorem]{Lemma}

\newdefinition{definition}[theorem]{Definition}
\newdefinition{remark}[theorem]{Remark}
\newdefinition{example}[theorem]{Example}
\newproof{proof}{Proof}
\numberwithin{equation}{section}
\newcommand{\R}{\mathbb R}
\newcommand{\Q}{\mathbb Q}
\newcommand{\Z}{\mathbb Z}
\newcommand{\fro}[1]{\lVert#1\rVert}
\newcommand{\T}{\mathsf T}
\newcommand{\Sg}{\mathfrak S}
\newcommand{\G}{\mathcal G}
\newcommand{\Tst}{T_*}
\DeclareMathOperator{\tr}{tr}
\DeclareMathOperator{\diag}{diag}
\DeclareMathOperator{\lcm}{lcm}
\newcommand{\repourl}{\url{https://github.com/renhu9120/laszlo-general-n}}
\begin{document}
\let\WriteBookmarks\relax
\shorttitle{L\'aszl\'o's three-matrix inequality in every order}
\shortauthors{R. Hu, P. Lian and Y. Tian}
\title[mode=title]{L\'aszl\'o's norm inequality for three real matrices in every order}
\author{R. Hu}
\author{P. Lian}
\author{Y. Tian}

\begin{abstract}
For real square matrices $A,B,C$ of a common order $n$ let $D=A[B,C]+B[C,A]+C[A,B]$ and $S=\fro A^2\fro{[B,C]}^2+\fro B^2\fro{[C,A]}^2+\fro C^2\fro{[A,B]}^2$, with the Frobenius norm. L\'aszl\'o asked whether $\fro D^2\le\frac32S$. We prove this inequality for every $n$ by a computer-assisted, dimension-free sum-of-squares argument with rational coefficients. The polynomial $16\fro B^4(\frac32S-\fro D^2)$ is written as a sum, over four symmetry images of $(A,B,C)$, of positive semidefinite quadratic forms in $625$ tensor-valued features of degree five; each feature is a partial contraction of $[x,y]\otimes z_1\otimes z_2\otimes z_3$ for letters $x,y,z_i\in\{A,B,C\}$. In coordinates adapted to the symmetric groups that permute the free tensor indices, the Gram matrices are given by $19$ positive definite rational matrices of total order $3857$. We prove a criterion that reduces the inequality in all orders to three finite properties of such data: relations among finitely many small rational matrices, positive semidefiniteness, and $31{,}390$ linear equations between rational numbers, one for each class of products of traces of words that occurs. For the data constructed here the three properties are verified in exact arithmetic. In addition, the statement, a version of the criterion and the optimality of the constant are formalised in the proof assistant Lean~4 with Mathlib, and a checker of the three properties, proved sound in Lean, accepts the data. The constant $\frac32$ is best possible for every $n\ge2$.
\end{abstract}
\begin{keywords}
Commutator \sep Frobenius norm \sep matrix inequality \sep sum of squares \sep trace polynomial \sep computer-assisted proof \sep Lean
\end{keywords}
\maketitle

\section{The inequality}\label{sec:intro}

\subsection{Statement}
Throughout, matrices are real and square, $\langle Y,Z\rangle=\tr(Y^\T Z)$, $\fro Y=\langle Y,Y\rangle^{1/2}$ is the Frobenius norm, and $[Y,Z]=YZ-ZY$. For a triple $X=(A,B,C)\in M_n(\R)^3$ put
\begin{align}
D(X)&=A[B,C]+B[C,A]+C[A,B]=ABC+BCA+CAB-ACB-BAC-CBA,\label{eq:D}\\
S(X)&=\fro A^2\fro{[B,C]}^2+\fro B^2\fro{[C,A]}^2+\fro C^2\fro{[A,B]}^2,\label{eq:S}\\
E(X)&=\tfrac32S(X)-\fro{D(X)}^2.\label{eq:E}
\end{align}
By the Cauchy--Schwarz inequality, $\fro D^2\le3S$. L\'aszl\'o \cite{Laszlo2022} raised the question whether the constant $3$ can be replaced by $\frac32$.

\begin{theorem}\label{thm:main}
For every $n\ge1$ and every $X=(A,B,C)\in M_n(\R)^3$,
\begin{equation}\label{eq:main}
\fro{D(X)}^2\le\frac32\,S(X).
\end{equation}
For every $n\ge2$ the constant $\frac32$ cannot be replaced by a smaller one.
\end{theorem}

The second assertion is elementary. Let
\begin{equation}\label{eq:pauli}
E_1=\begin{pmatrix}1&0\\0&-1\end{pmatrix},\qquad E_2=\begin{pmatrix}0&1\\1&0\end{pmatrix},\qquad E_3=\begin{pmatrix}0&1\\-1&0\end{pmatrix}.
\end{equation}
Then $[E_2,E_3]=-2E_1$, $[E_3,E_1]=-2E_2$, $[E_1,E_2]=2E_3$ and $E_1^2=E_2^2=-E_3^2=I$, so that $D(E_1,E_2,E_3)=-6I$, $\fro D^2=72$ and $S=3\cdot2\cdot8=48$. Bordering the three matrices by zeros gives equality in \eqref{eq:main} with $S\ne0$ in every order $n\ge2$.

\begin{remark}[Traceless matrices of order two]\label{rem:slice}
The matrices \eqref{eq:pauli} form a basis of the traceless real $2\times2$ matrices. For $a\in\R^3$ write $E(a)=a_1E_1+a_2E_2+a_3E_3$, and let $A=E(a)$, $B=E(b)$, $C=E(c)$. Then $\fro{E(a)}^2=2|a|^2$ and $[E(b),E(c)]=2E(J(b\times c))$ with $J=\diag(-1,-1,1)$; since $D$ is trilinear and alternating, $D(A,B,C)=\det(a,b,c)\,D(E_1,E_2,E_3)=-6\det(a,b,c)\,I$. Hence $\fro D^2=72\det(a,b,c)^2$ and $S=16\bigl(|a|^2|b\times c|^2+|b|^2|c\times a|^2+|c|^2|a\times b|^2\bigr)$. By Lagrange's identity $|a|^2|u|^2-(a\cdot u)^2=|a\times u|^2$,
\begin{equation}\label{eq:slice}
E(A,B,C)=24\bigl(|a\times(b\times c)|^2+|b\times(c\times a)|^2+|c\times(a\times b)|^2\bigr)\ \ge0 .
\end{equation}
On these triples, \eqref{eq:main} is therefore Hadamard's inequality $|\det(a,b,c)|\le|a|\,|b\times c|$, used once for each of the three vectors. If $S\ne0$, equality holds in \eqref{eq:main} if and only if $a,b,c$ are nonzero and pairwise orthogonal. Indeed, if the right-hand side of \eqref{eq:slice} vanishes and, say, $|a|\,|b\times c|\ne0$, then $a$ is a nonzero multiple of $b\times c$, so $\det(a,b,c)\ne0$, all three cross products are nonzero, and each vector is parallel to the cross product of the other two; the converse is clear. This remark concerns a six-parameter family only and is not used in the proof of Theorem~\ref{thm:main}.
\end{remark}

\subsection{Background}
Inequality \eqref{eq:main} is a three-matrix relative of the inequality $\fro{[A,B]}^2\le2\fro A^2\fro B^2$ conjectured by B\"ottcher and Wenzel \cite{BW2005}, which was proved for $n=3$ by L\'aszl\'o \cite{Laszlo2007} and in general by Vong and Jin \cite{VongJin2008}, Lu \cite{Lu2011}, B\"ottcher and Wenzel \cite{BW2008} and Audenaert \cite{Audenaert2010}; see the survey \cite{ChengJinVong2015}. In \cite{Laszlo2022} L\'aszl\'o studied norm bounds for products of three matrices and stated \eqref{eq:main} as an open problem. Wang \cite{Wang2023} and Li and Wang \cite{LiWang2026} proved \eqref{eq:main} for real $2\times2$ matrices when one of the three matrices is symmetric, respectively normal.

\subsection{Symmetries and the form of the proof}
The polynomial $E$ has the following symmetries. It is invariant under all permutations of $(A,B,C)$, since $S$ is symmetric and $D$ is alternating; under simultaneous transposition $\theta(A,B,C)=(A^\T,B^\T,C^\T)$, since $D(\theta X)=-D(X)^\T$; and under simultaneous orthogonal conjugation $X\mapsto(UAU^\T,UBU^\T,UCU^\T)$.

We prove \eqref{eq:main} by exhibiting an identity
\begin{equation}\label{eq:identity-intro}
16\,\fro B^4\,E(X)=\sum_{g\in\G}\Phi(gX),\qquad\Phi\ge0,
\end{equation}
valid in every order, where $\G=\{1,\sigma,\theta,\sigma\theta\}$ with $\sigma(A,B,C)=(C,B,A)$, and where $\Phi(X)$ is a positive semidefinite quadratic form in tensors built from $A,B,C$. Three different symmetries are involved and should be kept apart.
\begin{itemize}
\item The multiplier $\fro B^4$ singles out $B$. Of the symmetries of $E$, the identity \eqref{eq:identity-intro} retains $\sigma$ and $\theta$, through the sum over $\G$, and orthogonal conjugation, which acts on the tensors.
\item The tensors have $r\in\{0,2,4,6\}$ free indices, and the symmetric group $\Sg_r$ permutes them. The Gram matrix of $\Phi$ is a function on $\Sg_r$; it is described blockwise by matrices attached to representations of $\Sg_r$, in the spirit of \cite{GatermannParrilo2004}.
\item The inner products of the tensors are products of traces of words in the matrices and their transposes. The shape of such a product does not depend on $n$, and this is why one identity serves all orders. Optimisation over polynomials in traces of words is treated in \cite{KlepMagronVolcic2022}; the squares used here are norms of tensors rather than of matrices.
\end{itemize}
For each fixed $n$, expanding the tensor norms in coordinates and factoring the positive semidefinite Gram matrices turns \eqref{eq:identity-intro} into a representation of $16\fro B^4E$ as a sum of squares of real polynomials in the $3n^2$ matrix entries. The Gram matrices and the coefficients of the identity are rational; no rational square roots are claimed.

\subsection{Structure of the proof and of the paper}
The proof has a printed mathematical part and a computational part, which meet in a single statement.

Section~\ref{sec:tensors} introduces contracted products of matrices and shows that their inner products are products of traces of words, in a way that does not depend on $n$ (Lemma~\ref{lem:contraction}). Section~\ref{sec:criterion} proves a criterion (Theorem~\ref{thm:criterion}): for any finite list of tensor features and any finite block data of a prescribed type, three finite conditions (H1)--(H3) imply \eqref{eq:identity-intro} and hence \eqref{eq:main} in every order. Condition (H3) is a finite system of linear equations between rational numbers. No computation enters these two sections.

Section~\ref{sec:witness} specifies the witness: a list of $625$ features, given by an explicit rule, the coordinate conventions, and $19$ pairs of rational matrices $(V_\lambda,M_\lambda)$. The entries of these matrices are the only part of the proof that is not printed. Proposition~\ref{prop:verification} asserts that the witness satisfies (H1)--(H3). Section~\ref{sec:verification} describes the exact computations that establish it, with all bounds they require, and concludes the proof of Theorem~\ref{thm:main}; it also describes an independent formal verification in Lean~4.

Section~\ref{sec:construction}, which is not used in the proof, describes what sharpness imposes on certificates of this kind and how the witness was obtained. Section~\ref{sec:scope} states the scope of the result and two open questions. Appendix~\ref{app:conventions} collects the conventions needed to reconstruct every object from the text.

\section{Contracted tensors and formal trace monomials}\label{sec:tensors}

\subsection{Tensors and the action of the symmetric group}
For $r\ge0$ let $\mathcal T_r=(\R^n)^{\otimes r}$ be the space of real arrays $T=(T_{i_1\dots i_r})$, $1\le i_k\le n$, with $\langle T,T'\rangle=\sum_{i_1,\dots,i_r}T_{i_1\dots i_r}T'_{i_1\dots i_r}$; $\mathcal T_0=\R$. Permutations in $\Sg_r$ are multiplied by $(\sigma\tau)(k)=\sigma(\tau(k))$ and act on $\mathcal T_r$ by
\begin{equation}\label{eq:action}
(L_\tau T)_{i_1\dots i_r}=T_{i_{\tau(1)}\dots i_{\tau(r)}}.
\end{equation}
Then $L_\sigma L_\tau=L_{\sigma\tau}$ and every $L_\tau$ is orthogonal, so that
\begin{equation}\label{eq:shift}
\langle T,L_{\sigma^{-1}\pi}T'\rangle=\langle L_\sigma T,L_\pi T'\rangle\qquad(\sigma,\pi\in\Sg_r).
\end{equation}

\subsection{Contracted products}
Let $Y=(Y_0,\dots,Y_{q-1})$ be a list of $n\times n$ matrices, called \emph{objects}. The object $Y_j$ has two \emph{ports}: its row port $2j$ and its column port $2j+1$. Let $\mu$ be a set of pairwise disjoint two-element sets of ports (a \emph{matching}), and let $p_1<\dots<p_r$ be the unmatched ports. The \emph{contracted product} $m[Y;\mu]\in\mathcal T_r$ is
\begin{equation}\label{eq:monomial}
m[Y;\mu]_{i_1\dots i_r}=\sum_{k}\ \prod_{j=0}^{q-1}(Y_j)_{k_{2j}k_{2j+1}},
\end{equation}
where $k=(k_0,\dots,k_{2q-1})$ runs over all elements of $\{1,\dots,n\}^{2q}$ with $k_p=k_{p'}$ for $\{p,p'\}\in\mu$ and $k_{p_s}=i_s$ for $1\le s\le r$. For example, with two objects, $m[(Y_0,Y_1);\{\{1,2\}\}]=Y_0Y_1$, $m[(Y_0,Y_1);\{\{0,2\}\}]=Y_0^\T Y_1$ and $m[(Y_0,Y_1);\{\{0,3\},\{1,2\}\}]=\tr(Y_0Y_1)$.

\subsection{Words and trace monomials}
Fix an alphabet of symbols, each standing for a matrix, and for each symbol $a$ a further symbol $a^\T$. A \emph{word} is a nonempty finite sequence of symbols $a$ or $a^\T$; its value is the product of the corresponding matrices and transposes. Two words are \emph{equivalent} if one arises from the other by a cyclic rotation, or by reversing the order of the symbols and exchanging $a\leftrightarrow a^\T$ throughout; equivalent words have the same trace. A \emph{trace monomial} $\kappa$ is a finite multiset of equivalence classes of words, its value $\kappa(\cdot)$ is the product of the traces of its words, and its degree is the total length of its words. A \emph{formal trace polynomial} is a finite rational linear combination of trace monomials. We use the alphabet $\{A,B,C\}$, and occasionally an alphabet of objects.

\begin{lemma}[Complete contraction]\label{lem:contraction}
Let $Y=(Y_0,\dots,Y_{q-1})$ and $Y'=(Y'_0,\dots,Y'_{q'-1})$ be lists of objects, $\mu,\mu'$ matchings with the same number $r$ of unmatched ports $p_1<\dots<p_r$ and $p'_1<\dots<p'_r$, and $\tau\in\Sg_r$. There is a trace monomial $\kappa$ of degree $q+q'$ in the alphabet of the $q+q'$ objects, in which every object occurs exactly once and which depends only on $(q,\mu,q',\mu',\tau)$, such that
\[
\bigl\langle m[Y;\mu],L_\tau m[Y';\mu']\bigr\rangle=\kappa(Y,Y')
\]
for every $n$ and all matrices $Y_j,Y'_j\in M_n(\R)$.
\end{lemma}
\begin{proof}
By \eqref{eq:monomial} and \eqref{eq:action}, the left-hand side is the sum, over one index for each of the $2q+2q'$ ports, of the product of the $q+q'$ matrix entries, subject to the identifications given by $\mu$, by $\mu'$, and by the $r$ pairs $\{p_{\tau(k)},p'_k\}$: the $k$th free index of the second tensor is $i_{\tau(k)}$, which is the index at the free port $p_{\tau(k)}$ of the first. Together these pairs form a perfect matching of all ports. Consider the graph whose vertices are the ports and whose edges are the pairs of this perfect matching and the $q+q'$ pairs $\{$row port, column port$\}$ of the objects. Every vertex has degree two, so the graph is a disjoint union of cycles in which the two kinds of edges alternate; in particular every cycle passes through at least one object. Following a cycle, each object is traversed either from its row port to its column port, contributing the matrix, or from its column port to its row port, contributing its transpose, and the sum over the indices on the cycle is the trace of the resulting word. Another starting point or the opposite direction changes the word within its equivalence class. Nothing in this construction depends on $n$.
\end{proof}

If the objects are themselves products of letters $A,B,C$, substituting these products and their transposes into $\kappa$ gives a trace monomial of the letters. If an object is a commutator $[x,y]$, bilinearity gives a signed sum of trace monomials of the letters, with $[x,y]=xy-yx$ and $[x,y]^\T=y^\T x^\T-x^\T y^\T$.

\begin{example}\label{ex:contraction}
Take $Y=([A,B],B,C,B)$ with $\mu=\{\{0,2\}\}$ and $Y'=([A,C],B,B,B)$ with $\mu'=\{\{0,2\}\}$. The unmatched ports are $1,3,4,5,6,7$ in both cases, and
\[
m[Y;\mu]=U\otimes C\otimes B,\quad U=[A,B]^\T B,\qquad m[Y';\mu']=V\otimes B\otimes B,\quad V=[A,C]^\T B.
\]
Let $\tau\in\Sg_6$ be the cycle $1\mapsto2\mapsto3\mapsto1$. Then $(L_\tau m[Y';\mu'])_{i_1\dots i_6}=V_{i_2i_3}B_{i_1i_4}B_{i_5i_6}$ and
\[
\bigl\langle m[Y;\mu],L_\tau m[Y';\mu']\bigr\rangle=\sum U_{i_1i_2}V_{i_2i_3}C_{i_3i_4}B_{i_1i_4}\,B_{i_5i_6}B_{i_5i_6}=\tr\bigl(UVCB^\T\bigr)\,\tr\bigl(B^\T B\bigr).
\]
With $\tau^{-1}$ in place of $\tau$ one obtains $\tr(VUBC^\T)\tr(B^\T B)$ instead, a different trace monomial. Expanding the two commutators gives four signed trace monomials of degree ten in $A,B,C$.
\end{example}

\subsection{The group $\G$ on trace monomials}
The involutions $\sigma$ and $\theta$ act on trace monomials in the alphabet $\{A,B,C\}$: $\sigma$ exchanges the letters $A$ and $C$, and $\theta$ exchanges $a\leftrightarrow a^\T$ for every letter without changing the order of the symbols. (Reversal together with this exchange is already an equivalence of words.) These actions commute, define an action of $\G$, and satisfy $(g\kappa)(X)=\kappa(gX)$.

\section{A finite certificate criterion}\label{sec:criterion}

\subsection{Features and block data}

\begin{definition}[Features]\label{def:features}
A \emph{feature of level $r$} is a finite rational linear combination $F=\sum_sc_s\,m[Y^{(s)};\mu^{(s)}]$ of contracted products with $r$ unmatched ports, in which every object of every list $Y^{(s)}$ is a product of letters $A,B,C$ and every list contains the letter $A$ once, $B$ three times and $C$ once in total. It assigns to each $X=(A,B,C)\in M_n(\R)^3$ a tensor $F(X)\in\mathcal T_r$.
\end{definition}

\begin{definition}[Block data and the associated form]\label{def:blockdata}
Let $r\ge0$ and let $F_1,\dots,F_N$ be features of level $r$. A \emph{block} for this list consists of an integer $d\ge1$; rational $d\times d$ matrices $g_1,\dots,g_{r-1}$; a rational diagonal matrix $H=\diag(h_1,\dots,h_d)$; a rational matrix $V$ with $Nd$ rows, indexed by the pairs $(a,i)$ with $1\le a\le N$, $1\le i\le d$, and $m$ columns; and a rational symmetric $m\times m$ matrix $M$. Suppose that the $g_k$ satisfy the Coxeter relations
\begin{equation}\label{eq:coxeter}
g_k^2=I,\qquad g_kg_{k+1}g_k=g_{k+1}g_kg_{k+1},\qquad g_kg_l=g_lg_k\ \ (|k-l|\ge2),
\end{equation}
so that there is a unique homomorphism $\rho\colon\Sg_r\to GL_d(\Q)$ with $\rho(s_k)=g_k$ for the adjacent transpositions $s_k=(k\ k{+}1)$. Put
\begin{equation}\label{eq:P}
P=VMV^\T,\qquad y[a,b,\tau]=\frac{d}{r!}\sum_{i,j=1}^dP_{(a,i),(b,j)}\,\bigl(\rho(\tau)H\bigr)_{ij}\qquad(1\le a,b\le N,\ \tau\in\Sg_r).
\end{equation}
Given finitely many blocks $\lambda$ for the same list, with coefficients $y_\lambda$, the \emph{associated form} of level $r$ is
\begin{equation}\label{eq:Phi-r}
\Phi_r(X)=\sum_\lambda\ \sum_{a,b=1}^N\ \sum_{\tau\in\Sg_r}y_\lambda[a,b,\tau]\,\bigl\langle F_a(X),L_\tau F_b(X)\bigr\rangle .
\end{equation}
\end{definition}

\subsection{Positivity}
\begin{lemma}[Block positivity]\label{lem:positive}
In the situation of Definition~\ref{def:blockdata}, consider one block and assume that
\begin{equation}\label{eq:invariant}
h_i>0\ \ (1\le i\le d),\qquad g_k^\T H^{-1}g_k=H^{-1}\ \ (1\le k\le r-1),
\end{equation}
and that $P$ is positive semidefinite. Let $T_1,\dots,T_N\in\mathcal T_r$ and let $(Z_\nu)$ be an orthonormal basis of $\mathcal T_r$. With $R_\sigma=\rho(\sigma)H$ define the vectors $w(\nu,k)\in\R^{Nd}$, for $1\le k\le d$, by
\begin{equation}\label{eq:w}
w(\nu,k)_{(a,i)}=\sum_{\sigma\in\Sg_r}(R_\sigma)_{ki}\,\langle Z_\nu,L_\sigma T_a\rangle .
\end{equation}
Then
\begin{equation}\label{eq:posform}
\sum_{a,b=1}^N\sum_{\tau\in\Sg_r}y[a,b,\tau]\,\langle T_a,L_\tau T_b\rangle=\frac{d}{(r!)^2}\sum_{k=1}^d\frac1{h_k}\sum_\nu w(\nu,k)^\T P\,w(\nu,k)\ \ge0 .
\end{equation}
\end{lemma}
\begin{proof}
By \eqref{eq:invariant}, $\rho(\sigma)^\T H^{-1}\rho(\sigma)=H^{-1}$ for all $\sigma$, that is, $\rho(\sigma)^{-1}=H\rho(\sigma)^\T H^{-1}$. Hence $\rho(\sigma^{-1}\pi)H=H\rho(\sigma)^\T H^{-1}\rho(\pi)H=R_\sigma^\T H^{-1}R_\pi$ and
\[
y[a,b,\sigma^{-1}\pi]=\frac d{r!}\sum_{k=1}^d\frac1{h_k}\sum_{i,j}P_{(a,i),(b,j)}(R_\sigma)_{ki}(R_\pi)_{kj}.
\]
Each $\tau\in\Sg_r$ is $\sigma^{-1}\pi$ for exactly $r!$ pairs $(\sigma,\pi)$. By \eqref{eq:shift}, the left-hand side of \eqref{eq:posform} equals
\[
\frac1{r!}\sum_{\sigma,\pi}\sum_{a,b}y[a,b,\sigma^{-1}\pi]\langle L_\sigma T_a,L_\pi T_b\rangle
=\frac d{(r!)^2}\sum_{k}\frac1{h_k}\sum_{(a,i),(b,j)}P_{(a,i),(b,j)}\bigl\langle U^{(k)}_{a,i},U^{(k)}_{b,j}\bigr\rangle,
\qquad U^{(k)}_{a,i}=\sum_{\sigma}(R_\sigma)_{ki}L_\sigma T_a .
\]
Expanding $\langle U^{(k)}_{a,i},U^{(k)}_{b,j}\rangle=\sum_\nu\langle Z_\nu,U^{(k)}_{a,i}\rangle\langle Z_\nu,U^{(k)}_{b,j}\rangle$ and noting $\langle Z_\nu,U^{(k)}_{a,i}\rangle=w(\nu,k)_{(a,i)}$ gives \eqref{eq:posform}.
\end{proof}

For $r=0$ the group is trivial and the lemma says that $\sum_{a,b}P_{ab}T_aT_b\ge0$. The lemma does not require $\rho$ to be irreducible, nor the blocks to exhaust the representations of $\Sg_r$, nor any property of $V$.

\subsection{Orbit sums}
\begin{lemma}[Orbit normalisation]\label{lem:orbits}
Let $\mathcal U=\sum_\kappa u_\kappa\kappa$ and $\mathcal B=\sum_\kappa b_\kappa\kappa$ be formal trace polynomials in the alphabet $\{A,B,C\}$, and suppose that the function $X\mapsto\mathcal B(X)$ is $\G$-invariant in every order. For a $\G$-orbit $K$ of trace monomials put
\begin{equation}\label{eq:cK}
c_K=\sum_{\kappa\in K}u_\kappa,\qquad t_K=\frac14\sum_{\kappa\in K}b_\kappa .
\end{equation}
If $c_K=t_K$ for every orbit $K$, then $\sum_{g\in\G}\mathcal U(gX)=\mathcal B(X)$ for every $n$ and every $X\in M_n(\R)^3$.
\end{lemma}
\begin{proof}
For $\kappa\in K$ the function $\bar\kappa_K(X)=\sum_{g\in\G}\kappa(gX)=\sum_{g\in\G}(g\kappa)(X)$ does not depend on the choice of $\kappa$ in $K$; it equals $|\mathrm{Stab}_\G(\kappa)|\sum_{\eta\in K}\eta(X)$. Therefore $\sum_g\mathcal U(gX)=\sum_\kappa u_\kappa\sum_g\kappa(gX)=\sum_Kc_K\bar\kappa_K(X)$, and by invariance $\mathcal B(X)=\frac14\sum_g\mathcal B(gX)=\sum_Kt_K\bar\kappa_K(X)$.
\end{proof}

The lemma is a sufficient condition; it requires no statement about linear independence of the functions $\bar\kappa_K$.

\subsection{The criterion}
The \emph{multiplied target} is
\begin{equation}\label{eq:target}
\Tst(X)=16\,\fro B^4\,E(X).
\end{equation}
Its \emph{formal expansion} $\mathcal B=\sum_\kappa b_\kappa\kappa$ is obtained by writing $\fro Y^2=\tr(Y^\T Y)$ for every norm in \eqref{eq:S}, \eqref{eq:E} and \eqref{eq:target}, expanding the commutators and the six terms of $D$ in \eqref{eq:D}, and collecting equal trace monomials; it has degree ten. For features and block data of all levels, the \emph{formal expansion} $\mathcal U=\sum_\kappa u_\kappa\kappa$ of $\Phi=\sum_r\Phi_r$ is obtained by applying Lemma~\ref{lem:contraction} to every pair of contracted products occurring in \eqref{eq:Phi-r}, substituting the objects, and collecting equal trace monomials. Both expansions are finite and independent of $n$.

\begin{theorem}[Finite certificate criterion]\label{thm:criterion}
For each $r$ in a finite set of levels, let a finite list of features of level $r$ and finitely many blocks for it be given, and let $\Phi=\sum_r\Phi_r$. Suppose that
\begin{itemize}
\item[\textup{(H1)}] in every block, the matrices $g_k$ satisfy \eqref{eq:coxeter}, and $H$ satisfies \eqref{eq:invariant};
\item[\textup{(H2)}] in every block, $M$ is symmetric and positive semidefinite;
\item[\textup{(H3)}] $c_K=t_K$ for every $\G$-orbit $K$ of trace monomials, where $c_K$ and $t_K$ are defined by \eqref{eq:cK} from the formal expansions $\mathcal U$ of $\Phi$ and $\mathcal B$ of $\Tst$.
\end{itemize}
Then for every $n\ge1$ and every $X\in M_n(\R)^3$,
\begin{equation}\label{eq:identity}
\Tst(X)=\sum_{g\in\G}\Phi(gX)\qquad\text{and}\qquad\Phi(X)\ge0,
\end{equation}
and consequently $\fro{D(X)}^2\le\frac32S(X)$.
\end{theorem}
\begin{proof}
$\Tst$ is $\G$-invariant: $E$ is invariant under $\sigma$ and $\theta$, and $\fro B$ is unchanged by both. By (H3) and Lemma~\ref{lem:orbits}, the identity in \eqref{eq:identity} holds. By (H2), $P=VMV^\T$ is positive semidefinite in every block; by (H1), Lemma~\ref{lem:positive} applies with $T_a=F_a(X)$ and gives $\Phi(X)\ge0$. Hence $16\fro B^4E(X)\ge0$. If $B\ne0$ this is \eqref{eq:main}. If $B=0$ then $D(X)=0$ and \eqref{eq:main} holds trivially.
\end{proof}

Condition (H3) is a finite system: only the orbits of the finitely many trace monomials occurring in $\mathcal U$ or $\mathcal B$ need to be considered, and each $c_K$ is an explicit linear form in the coefficients $y_\lambda[a,b,\tau]$.

\begin{remark}[The equations (H3) are also necessary]\label{rem:stable}
Let a formal trace polynomial of degree $m\le n$, in letters and their transposes, vanish as a function on tuples of $n\times n$ real matrices. Then all its coefficients are zero. Indeed, one may separate the multihomogeneous components and polarise, so that each of the $m$ positions carries its own matrix variable. A multilinear trace monomial is then the same thing as a perfect matching of the $2m$ row and column ports of the variables, namely the matching of its index contractions; conversely, the matching determines the words up to cyclic rotation, reversal with transposition, and the order of the factors, as in the proof of Lemma~\ref{lem:contraction}. Fix a matching, attach the distinct basis vectors $e_1,\dots,e_m$ of $\R^n$ to its $m$ pairs, and substitute for each variable the matrix $e_ie_j^\T$, where $e_i$ and $e_j$ are attached to its row and its column port. The chosen trace monomial then takes the value $1$, and every other one contracts two distinct basis vectors and takes the value $0$. Hence the coefficient of the chosen monomial vanishes. In particular, a polynomial identity of degree ten between trace polynomials that holds for $n=10$ holds formally, and therefore in every order. This is a special case of Procesi's description of the trace identities of the orthogonal group \cite[Proposition~8.3(c)]{Procesi1976}. Consequently, (H3) is not only sufficient but also necessary for the identity in \eqref{eq:identity}: with the notation of the proof of Lemma~\ref{lem:orbits}, $\sum_g\mathcal U(gX)-\mathcal B(X)=\sum_K(c_K-t_K)\bar\kappa_K(X)$, where $\bar\kappa_K$ is a positive multiple of the sum of the trace monomials in $K$, and distinct orbits are disjoint. If this function of degree ten vanishes on $M_{10}(\R)^3$, all the numbers $c_K-t_K$ vanish. This remark is not used in the proof of Theorem~\ref{thm:main}.
\end{remark}

\section{The rational witness}\label{sec:witness}

\subsection{The feature list}
All features of the witness are partial contractions of a commutator of two letters with three further letters.

\begin{definition}[Candidates]\label{def:candidates}
The three \emph{families} are, in this order,
\begin{equation}\label{eq:families}
(x,y;\,z_1,z_2,z_3)=(A,B;\,B,C,B),\qquad(A,C;\,B,B,B),\qquad(B,C;\,A,B,B).
\end{equation}
For a family, consider the list of four objects $Y=([x,y],z_1,z_2,z_3)$ with ports $0,\dots,7$; the ports of the commutator are $0,1$ and those of $z_i$ are $2i,2i+1$. A matching is written as the increasing sequence of its pairs, each pair with its smaller port first, and matchings are compared lexicographically. Two matchings are \emph{equivalent} if one arises from the other by a permutation of those of the objects $z_1,z_2,z_3$ that carry equal letters, each object keeping its row and its column port. For $r\in\{0,2,4,6\}$, the \emph{candidates of level $r$} of the family are the matchings with $(8-r)/2$ pairs that do not contain the pair $\{0,1\}$ and that are lexicographically least in their equivalence class, in lexicographic order. The candidate $\mu$ defines the feature $F=m[([x,y],z_1,z_2,z_3);\mu]$ of level $r$.
\end{definition}

A matching containing $\{0,1\}$ would produce the factor $\tr[x,y]=0$. Writing $[x,y]=xy-yx$ exhibits $F$ as a difference of two contracted products of five letters, so that $F$ is a feature in the sense of Definition~\ref{def:features}; it is homogeneous of degree $1$ in $A$, $3$ in $B$ and $1$ in $C$.

\begin{definition}[The feature list of the witness]\label{def:list}
From the candidates of each level, taken family by family in the order \eqref{eq:families}, delete those selected by the following three rules, and keep the order of the others.
\begin{itemize}
\item[\textup{(S1)}] \emph{Traces of single letters.} Delete $\mu$ if it contains $\{2,3\}$, $\{4,5\}$ or $\{6,7\}$.
\item[\textup{(S2)}] \emph{Vanishing traces with the commutator.} Starting from the column port $1$ of the commutator, follow $\mu$: if the current port is matched with the row port of an object $z_i$ whose letter is $x$ or $y$, pass to the column port of $z_i$ and repeat. Delete $\mu$ if this path reaches the row port $0$ of the commutator.
\item[\textup{(S3)}] \emph{Eight further omissions.} Delete the candidates
\[
\{\{2,7\},\{3,6\}\}\ (r=4),\qquad\{\{2,6\}\},\ \{\{2,7\}\},\ \{\{3,7\}\}\ (r=6)
\]
of the first family and
\[
\{\{4,7\},\{5,6\}\}\ (r=4),\qquad\{\{4,6\}\},\ \{\{4,7\}\},\ \{\{5,7\}\}\ (r=6)
\]
of the third family.
\end{itemize}
The remaining candidates, in order, define the features $F^{(r)}_1,\dots,F^{(r)}_{N_r}$.
\end{definition}

The numbers are given in Table~\ref{tab:features}; in total there are $72+326+196+31=625$ features. The three rules have different status. A candidate deleted by (S1) has a factor $\tr z_i$. A candidate deleted by (S2) has a factor $\tr([x,y]B)$ or $\tr([x,y]B^2)$ with $B\in\{x,y\}$, which vanishes, so the feature is identically zero; one can check that, among the candidates surviving (S1), these sixteen are the only ones that vanish identically. The orientation in (S2) matters: the candidate $\{\{0,2\},\{1,3\}\}$ of the first family has the factor $\tr([A,B]B^\T)$, which does not vanish, and it is kept. The eight candidates deleted by (S3) do not vanish. In the first family they are the one with the factor $\tr(B^2)$ formed by the two objects $B$, and the three in which the two objects $B$ are joined by a single contraction and nothing else is contracted; in the third family, the same. They are omitted because they turned out to be inactive in the numerical solution from which the witness was derived (Section~\ref{sec:construction}); that the list without them suffices is part of what the witness proves.

\begin{table}
\caption{Numbers of candidates of level $r$, of deletions by the rules (S1)--(S3) applied in this order, and of features, in total and for the three families \eqref{eq:families}.}\label{tab:features}
\begin{tabular*}{\tblwidth}{@{}LLLLLLL@{}}
\toprule
$r$ & candidates & (S1) & (S2) & (S3) & $N_r$ & by family\\
\midrule
$0$ & $114$ & $38$ & $4$ & $0$ & $72$ & $30,\ 12,\ 30$\\
$2$ & $467$ & $131$ & $10$ & $0$ & $326$ & $137,\ 52,\ 137$\\
$4$ & $250$ & $50$ & $2$ & $2$ & $196$ & $82,\ 32,\ 82$\\
$6$ & $42$ & $5$ & $0$ & $6$ & $31$ & $12,\ 7,\ 12$\\
\midrule
total & $873$ & $224$ & $16$ & $8$ & $625$ & \\
\bottomrule
\end{tabular*}
\end{table}

\subsection{The blocks}
For each $r\in\{0,2,4,6\}$ the witness has one block for each partition $\lambda$ of $r$, in total $1+2+5+11=19$ blocks. In the block $\lambda$:
\begin{itemize}
\item $d_\lambda$ is the number of standard Young tableaux of shape $\lambda$, and the matrices $g^\lambda_1,\dots,g^\lambda_{r-1}$ and $H_\lambda$ are those of Young's seminormal form, with the conventions of Appendix~\ref{app:seminormal}. They are given there by an explicit rule; for the proof it is irrelevant where they come from, since conditions \eqref{eq:coxeter} and \eqref{eq:invariant} are verified directly.
\item $V_\lambda$ is a rational matrix with $N_rd_\lambda$ rows and $m_\lambda$ columns of the following shape: the row indices are divided into $m_\lambda$ \emph{free} and $N_rd_\lambda-m_\lambda$ \emph{pivot} indices, the rows of the free indices form an identity matrix, and the rows of the pivot indices are sparse. In particular $V_\lambda$ has full column rank.
\item $M_\lambda$ is a rational symmetric matrix of order $m_\lambda$.
\end{itemize}
The sizes are listed in Table~\ref{tab:blocks}; $\sum_\lambda m_\lambda=3857$. The entries of $V_\lambda$ and $M_\lambda$ are rational numbers whose numerators and denominators have up to about five thousand bits. They are the numerical data of the proof and are not printed; their encoding is fixed in Appendix~\ref{app:data}, and the data are available at \repourl. The coefficients \eqref{eq:P} comprise $72^2+2\cdot326^2+24\cdot196^2+720\cdot31^2=1{,}831{,}640$ rational numbers $y_r[a,b,\tau]=\sum_{\lambda\vdash r}y_\lambda[a,b,\tau]$.

\begin{table}
\caption{The $19$ blocks of the witness: partition $\lambda$ of $r$, dimension $d_\lambda$, number $N_rd_\lambda$ of rows of $V_\lambda$, and order $m_\lambda$ of $M_\lambda$.}\label{tab:blocks}
\begin{tabular*}{\tblwidth}{@{}LLLLL@{\qquad}LLLLL@{}}
\toprule
$r$ & $\lambda$ & $d_\lambda$ & $N_rd_\lambda$ & $m_\lambda$ & $r$ & $\lambda$ & $d_\lambda$ & $N_rd_\lambda$ & $m_\lambda$\\
\midrule
$0$ & $\emptyset$ & $1$ & $72$ & $50$ & $6$ & $(5,1)$ & $5$ & $155$ & $105$\\
$2$ & $(2)$ & $1$ & $326$ & $263$ & $6$ & $(4,2)$ & $9$ & $279$ & $199$\\
$2$ & $(1,1)$ & $1$ & $326$ & $264$ & $6$ & $(4,1,1)$ & $10$ & $310$ & $216$\\
$4$ & $(4)$ & $1$ & $196$ & $157$ & $6$ & $(3,3)$ & $5$ & $155$ & $116$\\
$4$ & $(3,1)$ & $3$ & $588$ & $485$ & $6$ & $(3,2,1)$ & $16$ & $496$ & $360$\\
$4$ & $(2,2)$ & $2$ & $392$ & $323$ & $6$ & $(3,1,1,1)$ & $10$ & $310$ & $212$\\
$4$ & $(2,1,1)$ & $3$ & $588$ & $473$ & $6$ & $(2,2,2)$ & $5$ & $155$ & $117$\\
$4$ & $(1,1,1,1)$ & $1$ & $196$ & $153$ & $6$ & $(2,2,1,1)$ & $9$ & $279$ & $205$\\
$6$ & $(6)$ & $1$ & $31$ & $17$ & $6$ & $(2,1,1,1,1)$ & $5$ & $155$ & $115$\\
 & & & & & $6$ & $(1,1,1,1,1,1)$ & $1$ & $31$ & $27$\\
\bottomrule
\end{tabular*}
\end{table}

\subsection{The target}
The formal expansion $\mathcal B$ of the multiplied target \eqref{eq:target} can be written down by hand. Every trace monomial in it contains the factor $\tr(B^\T B)^2$ from the multiplier. The terms of $\fro A^2\fro{[B,C]}^2$ and its two analogues contribute two further words, and the terms of $\fro D^2$ one word of length six. Grouping into $\G$-orbits gives twelve orbits with $t_K\ne0$; they are listed in Table~\ref{tab:target}. As a check, the two orbits consisting of a single trace monomial have $t_K=\frac14b_\kappa$: the monomial $\tr(ABCA^\T B^\T C^\T)$ occurs in $\fro D^2$ with coefficient $-2$, whence $t_K=\frac14\cdot(-16)\cdot(-2)=8$, and $\tr(ACA^\T C^\T)\tr(B^\T B)$ occurs in $\fro{[C,A]}^2$ with coefficient $-2$, whence $t_K=\frac14\cdot24\cdot(-2)=-12$.

\begin{table}
\caption{The twelve $\G$-orbits $K$ with $t_K\ne0$ in the formal expansion of $\Tst=16\fro B^4E$. A representative is given by its words; lower-case letters denote transposes, a comma separates the traces, and the common factor $\tr(Bb)^2$ is omitted. For example, the first entry stands for $\tr(AA^\T)\tr(BB^\T C^\T C)\tr(BB^\T)^2$.}\label{tab:target}
\begin{tabular*}{\tblwidth}{@{}LLL@{\qquad\qquad}LLL@{}}
\toprule
representative & $|K|$ & $t_K$ & representative & $|K|$ & $t_K$\\
\midrule
$Aa,\ BbcC$ & $4$ & $24$ & $ABacbC$ & $2$ & $-16$\\
$Aa,\ BCbc$ & $2$ & $-24$ & $ABbcaC$ & $2$ & $16$\\
$AacC,\ Bb$ & $2$ & $12$ & $ABCabc$ & $1$ & $8$\\
$ACac,\ Bb$ & $1$ & $-12$ & $ABCacb$ & $4$ & $-32$\\
$AabcBC$ & $4$ & $32$ & $ABcabC$ & $2$ & $16$\\
$AabcCB$ & $2$ & $-8$ & $AacbBC$ & $4$ & $-16$\\
\bottomrule
\end{tabular*}
\end{table}

\section{Verification and proof of Theorem~\ref{thm:main}}\label{sec:verification}

\begin{proposition}[Finite verification of the witness]\label{prop:verification}
For the feature lists of Definition~\ref{def:list} and the $19$ blocks of Section~\ref{sec:witness}:
\begin{itemize}
\item[\textup{(i)}] in every block the matrices $g^\lambda_k$ satisfy the Coxeter relations \eqref{eq:coxeter}, the diagonal entries of $H_\lambda$ are positive, and $(g^\lambda_k)^\T H_\lambda^{-1}g^\lambda_k=H_\lambda^{-1}$;
\item[\textup{(ii)}] every $M_\lambda$ is symmetric and positive definite;
\item[\textup{(iii)}] $c_K=t_K$ for each of the $31{,}390$ orbits $K$ of trace monomials that occur in the formal expansion of $\Phi$, and no other orbit occurs in the formal expansion of $\Tst$.
\end{itemize}
\end{proposition}

By Theorem~\ref{thm:criterion}, Proposition~\ref{prop:verification} implies Theorem~\ref{thm:main}; sharpness was shown in Section~\ref{sec:intro}. The rest of this section describes how the three statements were verified. All verifications are computations with rational numbers or with integers of bounded size in which no rounding occurs.

\subsection{Representations}
Statement (i) concerns $72$ rational matrices $g^\lambda_k$ and $19$ diagonal matrices $H_\lambda$ of order at most $16$ and was checked by direct multiplication. The matrices $\rho_\lambda(\tau)$, $\tau\in\Sg_r$, needed in \eqref{eq:P} are obtained by multiplying generators: $\rho_\lambda(\tau s_k)=\rho_\lambda(\tau)g^\lambda_k$.

\subsection{Positive definiteness}
\begin{lemma}\label{lem:pd}
Let $M$ be a real symmetric matrix, $R$ a real square matrix of the same order, $\delta>0$ and $\Delta=M-R^\T R-\delta I$. If $\fro\Delta<\delta$, then $x^\T Mx\ge(\delta-\fro\Delta)\lVert x\rVert^2$ for all $x$; in particular $M$ is positive definite.
\end{lemma}
\begin{proof}
$x^\T Mx=\lVert Rx\rVert^2+\delta\lVert x\rVert^2+x^\T\Delta x\ge(\delta-\fro\Delta)\lVert x\rVert^2$.
\end{proof}
For each block, symmetry of $M_\lambda$ was checked exactly. A rational number $\delta>0$ and a rational matrix $R$ were then chosen: $\delta$ about half of the numerically computed smallest eigenvalue of $M_\lambda$, and $R$ a floating-point Cholesky factor of $M_\lambda-\delta I$, read as a matrix of dyadic rationals. The matrix $\Delta=M_\lambda-R^\T R-\delta I$ was formed in rational arithmetic and the inequality $\sum_{i,j}\Delta_{ij}^2<\delta^2$ was verified in rational arithmetic. The floating-point computations serve only to propose $\delta$ and $R$; any pair $(\delta,R)$ passing the exact test proves (ii). Over the $19$ blocks the values used satisfy, to the accuracy shown, $\delta\ge9.6\cdot10^{-9}$ and $\fro\Delta/\delta\le3.5\cdot10^{-7}$.

\subsection{The coefficient equations}
By Lemma~\ref{lem:contraction} and the remark following it, each triple $(a,b,\tau)$ of level $r$ contributes four signed trace monomials to the formal expansion of $\Phi$, one for each choice of a term in the two commutators. There are $4\cdot1{,}831{,}640=7{,}326{,}560$ such contributions. For each of them the trace monomial is determined by the cycle construction in the proof of Lemma~\ref{lem:contraction}, brought to a canonical form under the equivalence of words and the order of the factors, and replaced by a canonical representative of its $\G$-orbit. In this way $31{,}390$ orbits arise, and $c_K$ is the signed sum of the corresponding numbers $y_r[a,b,\tau]$. The twelve orbits of Table~\ref{tab:target} are among them.

The equations $c_K=t_K$ are equations between rational numbers with large numerators and denominators. They were verified by computing modulo sufficiently many primes, with the following explicit bound.

For a block $\lambda$ of level $r$ write $C^\lambda_{ij\tau}=\frac{d_\lambda}{r!}(\rho_\lambda(\tau)H_\lambda)_{ij}$, so that $y_\lambda[a,b,\tau]=\sum_{i,j}(V_\lambda M_\lambda V_\lambda^\T)_{(a,i),(b,j)}C^\lambda_{ij\tau}$. Let $q_M^\lambda$, $q_V^\lambda$, $q_C^\lambda$ be common denominators of the entries of $M_\lambda$, $V_\lambda$ and $C^\lambda$, and let
\[
Q=\lcm_\lambda\ q_M^\lambda\,(q_V^\lambda)^2\,q_C^\lambda .
\]
Every $y_\lambda[a,b,\tau]$ is a sum of products of one entry of $M_\lambda$, two entries of $V_\lambda$ and one entry of $C^\lambda$; hence $Qy_r[a,b,\tau]\in\Z$ for all $r,a,b,\tau$. Moreover, with $\lVert\cdot\rVert_{\max}$ the largest absolute value of an entry,
\[
|y_r[a,b,\tau]|\le\mathsf Y:=\sum_\lambda d_\lambda^2\,m_\lambda^2\,\lVert V_\lambda\rVert_{\max}^2\,\lVert M_\lambda\rVert_{\max}\,\lVert C^\lambda\rVert_{\max},
\]
since the sum defining an entry of $V_\lambda M_\lambda V_\lambda^\T$ has $m_\lambda^2$ terms and the sum over $(i,j)$ has $d_\lambda^2$. The numbers $t_K$ are integers with $|t_K|\le32$. Since $c_K$ is a sum of at most $L=7{,}326{,}560$ numbers $\pm y_r[a,b,\tau]$,
\begin{equation}\label{eq:crt}
Q(c_K-t_K)\in\Z,\qquad|Q(c_K-t_K)|\le Q\,(L\,\mathsf Y+32)=:\mathsf B .
\end{equation}
For the witness, $Q$ has $5116$ bits and $2\mathsf B<2^{5171}$. Let $p_1>p_2>\dots>p_{167}$ be the $167$ largest primes below $2^{31}$ that do not divide $Q$. Since $Q<2^{5116}$, at most $170$ primes exceeding $2^{30}$ divide $Q$, and there are more than $167+170$ primes between $2^{31}-10001$ and $2^{31}$; hence every $p_i$ exceeds $2^{31}-10001$ and $p_1\cdots p_{167}>(2^{31}-10001)^{167}>2^{5171}>2\mathsf B$. For each $p_i$, the residues of all $y_r[a,b,\tau]$ modulo $p_i$ were computed from the residues of the entries of $M_\lambda$, $V_\lambda$ and $C^\lambda$, and the residues of $c_K-t_K$ were found to vanish for all $31{,}390$ orbits. By \eqref{eq:crt} and the Chinese remainder theorem, $c_K=t_K$. In this computation every sum is a sum of fewer than $2^{22}$ integers between $0$ and $2^{31}$ and is evaluated without rounding.

\subsection{What the proof depends on}
The proof of Theorem~\ref{thm:main} depends on: the mathematics of Sections~\ref{sec:tensors}--\ref{sec:witness}; the correct decoding of the data $(V_\lambda,M_\lambda)$; and the correctness of the finite exact computations just described. It does not depend on how the witness was found, on the considerations of Section~\ref{sec:construction}, or on any numerical computation with rounding.

\subsection{Formal verification in Lean}\label{sec:lean}
Independently of the computations above, the argument was formalised in the proof assistant Lean~4 \cite{deMouraUllrich2021} with the library Mathlib \cite{Mathlib2020}. The formal statement is \eqref{eq:main} for every $n\ge0$ and all real $n\times n$ matrices $A,B,C$, with $\fro X^2=\tr(X^\T X)$; the optimality of the constant for every $n\ge2$ is proved separately, from the example of Section~\ref{sec:intro}.

The formalisation consists of three parts.
\begin{itemize}
\item[\textup{(a)}] A version of Theorem~\ref{thm:criterion}. Contracted products are represented by lists of contractions between the indices of five letters, without any well-formedness condition, and the gluing of two features is proved to give the inner product of Lemma~\ref{lem:contraction}. Positivity of a block is proved from a family of matrices $T(\sigma)$, $\sigma\in\Sg_r$, that is multiplicative and preserves the form $H^{-1}$, as in \eqref{eq:invariant}, and from positive semidefiniteness of $V M V^\T$. Lemma~\ref{lem:pd} and the invariance of the target under $\G$ are proved as well.
\item[\textup{(b)}] A checker, written as a function in Lean, that takes the data of Section~\ref{sec:witness} and tests three conditions. First, for every block it tabulates $T(\sigma)$ for all $\sigma\in\Sg_r$ from the generators $g^\lambda_k$ and checks $T(1)=I$, $T(\sigma s_k)=T(\sigma)g^\lambda_k$ and $T(\sigma)^\T H_\lambda^{-1}T(\sigma)=H_\lambda^{-1}$ for all $\sigma$ and $k$, and $H_\lambda>0$; multiplicativity of $T$ then follows from the fact, taken from Mathlib, that the adjacent transpositions generate $\Sg_r$. Second, it checks the inequality of Lemma~\ref{lem:pd} in integer form, for a dyadic matrix $R$ and a dyadic number $\delta$ supplied with the data. Third, it computes all coefficients $c_K$ exactly, in rational arithmetic and without reduction modulo primes, and compares them with the target coefficients. Here $K$ runs over normal forms of glued contraction patterns under $\G$. The normal forms are computed by a heuristic. Each normalisation step is proved to preserve the value summed over $\G$, and two patterns are identified only after exact comparison of their normal forms, so a failure of the heuristic can only cause a rejection. For the witness, $31{,}390$ normal forms occur.
\item[\textup{(c)}] A theorem, proved in Lean, stating that for any data on which the checker returns the value \emph{true}, inequality \eqref{eq:main} holds for every $n$.
\end{itemize}
The proofs contain no unproved steps and use only the standard axioms of Lean (propositional extensionality, the axiom of choice and soundness of quotients). The checker was evaluated on the data of Section~\ref{sec:witness} by the compiled code of the Lean system, with arbitrary-precision integers; it returned \emph{true} in about twenty minutes on one processor core. Changing a single entry of one matrix $M_\lambda$, or omitting one block, makes it return \emph{false}.

The formal proof therefore rests on the logical kernel of Lean, the formal statement of \eqref{eq:main}, and the correctness of the compiled evaluation of the checker. It does not depend on the computations described earlier in this section, and the computation of the coefficients $c_K$ in it is exact rather than modular. The program that reads the data is not part of this basis, since the theorem in (c) holds for arbitrary data. The formalisation is available at \repourl.

\section{Equality, jets and the face of the witness}\label{sec:construction}

Nothing in this section is used in the proof of Theorem~\ref{thm:main}. It describes what sharpness imposes on every certificate of the present kind, and how the witness was obtained.

\subsection{Evaluation vectors and jets}
Because \eqref{eq:main} is sharp, the matrices $P_\lambda$ of any solution are singular. The following proposition makes this precise. It applies to any block data satisfying (H1)--(H3), with arbitrary positive semidefinite $P_\lambda$ in place of $V_\lambda M_\lambda V_\lambda^\T$; we call such $P_\lambda$ \emph{feasible}. For a block $\lambda$ of level $r$, a triple $X$, a tensor $Z\in\mathcal T_r$ and $1\le k\le d_\lambda$, define the \emph{evaluation vector} $w_\lambda(X,Z,k)\in\R^{N_rd_\lambda}$ by
\begin{equation}\label{eq:evalvec}
w_\lambda(X,Z,k)_{(a,i)}=\sum_{\sigma\in\Sg_r}\bigl(\rho_\lambda(\sigma)H_\lambda\bigr)_{ki}\,\bigl\langle Z,L_\sigma F^{(r)}_a(X)\bigr\rangle .
\end{equation}

\begin{proposition}[Evaluation kernels and jets]\label{prop:jets}
Let $(P_\lambda)$ be feasible.
\begin{itemize}
\item[\textup{(a)}] If $\Tst(X)=0$, then $w_\lambda(gX,Z,k)\in\ker P_\lambda$ for all $g\in\G$ and all $\lambda,Z,k$. This holds in particular at every triple with equality in \eqref{eq:main}.
\item[\textup{(b)}] Let $t\mapsto X(t)$ be a polynomial curve with $\Tst(X(t))=O(t^s)$ as $t\to0$. Then for every $j$ with $2j<s$, the coefficient of $t^j$ in $w_\lambda(gX(t),Z,k)$ lies in $\ker P_\lambda$, for all $g,\lambda,Z,k$.
\end{itemize}
\end{proposition}
\begin{proof}
By \eqref{eq:identity} and \eqref{eq:posform}, for an orthonormal basis $(Z_\nu)$ of $\mathcal T_r$,
\[
\Tst(X)=\sum_{g\in\G}\sum_{r}\sum_{\lambda\vdash r}\frac{d_\lambda}{(r!)^2}\sum_{k}\frac1{(H_\lambda)_{kk}}\sum_\nu\bigl\lVert P_\lambda^{1/2}w_\lambda(gX,Z_\nu,k)\bigr\rVert^2,
\]
a sum of nonnegative terms with positive weights. If $\Tst(X)=0$, every term vanishes; (a) follows since $\ker P_\lambda^{1/2}=\ker P_\lambda$ and $w_\lambda$ is linear in $Z$. Along a curve, every term is $O(t^s)$, so the polynomial vector $P_\lambda^{1/2}w_\lambda(gX(t),Z_\nu,k)$ is $O(t^{s/2})$, and its coefficients of order $j<s/2$ vanish.
\end{proof}

\emph{Equality triples.} By Remark~\ref{rem:slice}, the triples $A=E(a)$, $B=E(b)$, $C=E(c)$ with nonzero pairwise orthogonal $a,b,c\in\R^3$ satisfy $\fro D^2=\frac32S\ne0$. The same holds for their simultaneous orthogonal conjugates and their extensions by zero to any order $n\ge2$, and (a) applies to all of them.

\emph{Scalar-centred curves.} Let $U,V,W$ be traceless $2\times2$ matrices spanning a space of dimension at most two, let $a,b,c$ be nonzero reals with $a[V,W]=b[W,U]=c[U,V]=:N$, and let
\[
A=aI+tU,\qquad B=bI+tV,\qquad C=cI+tW .
\]
Since $D(I,V,W)=[V,W]$ and $D(U,V,W)=0$ for linearly dependent $U,V,W$, one finds $D(X(t))=3t^2N$ exactly. Since $\fro{aI+tU}^2=2a^2+t^2\fro U^2$ and $\fro{[B,C]}^2=t^4\fro N^2/a^2$,
\[
E(X(t))=\tfrac32\,t^6\bigl(\fro U^2\fro{[V,W]}^2+\fro V^2\fro{[W,U]}^2+\fro W^2\fro{[U,V]}^2\bigr):
\]
the terms of order four cancel. Thus $\Tst(X(t))=O(t^6)$, and (b) applies with $j\le2$. Each feature is $O(t^2)$ along the curve, because its commutator is; its coefficient of order two is obtained by putting the commutator of the traceless parts into the commutator object and the scalar parts into the three other objects.

For example, $a=b=c=1$, $U=E_1$, $V=E_2$, $W=-E_1-E_2$ gives $N=2E_3$ and
\[
\fro{D}^2=72\,t^4,\qquad S=48\,t^4+64\,t^6,\qquad E=96\,t^6,\qquad\frac{\fro D^2}{S}=\frac{3/2}{1+\frac43t^2}\quad(t\ne0).
\]
At $t=0$ the three matrices are scalar and both sides of \eqref{eq:main} vanish; the ratio tends to $\frac32$ as $t\to0$. Since all features vanish to second order at $t=0$, the evaluation vectors at the scalar triple are zero, and the information lies in the coefficients of $t^2$: sharpness constrains a certificate through jets and not only through values at equality triples.

\subsection{The face of the witness}
For the witness put $\mathcal K_\lambda=\ker V_\lambda^\T\subset\R^{N_rd_\lambda}$. Since $V_\lambda$ has full column rank and $M_\lambda$ is positive definite,
\[
\ker P_\lambda=\mathcal K_\lambda,\qquad\operatorname{rank}P_\lambda=m_\lambda,\qquad\dim\mathcal K_\lambda=N_rd_\lambda-m_\lambda ;
\]
the dimensions can be read off from Table~\ref{tab:blocks}. Thus the witness lies in the relative interior of the face of the positive semidefinite cone that consists of the matrices vanishing on $\mathcal K_\lambda$. By Propositions~\ref{prop:verification} and~\ref{prop:jets}, the spaces $\mathcal K_\lambda$ contain all evaluation vectors at triples with $\Tst=0$ and all the jet coefficients described in Proposition~\ref{prop:jets}(b).

\subsection{How the witness was obtained}
With the features fixed, the unknowns are the coefficients $y_r[a,b,\tau]$. The conditions are the linear equations $c_K=t_K$ and the requirement that the kernel $((a,\sigma),(b,\pi))\mapsto y_r[a,b,\sigma^{-1}\pi]$ on $\{1,\dots,N_r\}\times\Sg_r$ be positive semidefinite. Decomposing the regular representation of $\Sg_r$ turns the latter into positive semidefiniteness of one matrix $P_\lambda$ of order $N_rd_\lambda$ for each partition $\lambda$ of $r$, related to $y_r$ by \eqref{eq:P}; this reduction is standard \cite{GatermannParrilo2004}. The resulting semidefinite programme was solved numerically. In accordance with Proposition~\ref{prop:jets}, the numerical solutions are singular. Rational subspaces $\mathcal K_\lambda$ were chosen to match their numerical kernels, and the problem was restricted to the corresponding face by the substitution $P_\lambda=V_\lambda M_\lambda V_\lambda^\T$. On this face the problem is strictly feasible, which makes exact rounding possible in the spirit of \cite{PeyrlParrilo2008}: a numerical solution with all $M_\lambda$ positive definite was rounded to rational matrices, and the remaining residual in the equations $c_K=t_K$ was removed by solving a rational linear system exactly. The correction is small and leaves every $M_\lambda$ positive definite; it is the source of the large denominators in the data. The choice of the face and all numerical steps are part of the search only: the proof uses the resulting matrices $V_\lambda$ and $M_\lambda$ through Proposition~\ref{prop:verification} and nothing else.

\section{Scope and open questions}\label{sec:scope}

\emph{Scope.} Theorem~\ref{thm:main} concerns real matrices. The reduction of words in Section~\ref{sec:tensors} uses transposes and the real inner product; the analogous question for complex matrices and adjoints leads to a different system of coefficient equations, which we have not studied.

\emph{A symmetric multiplier.} Applying \eqref{eq:identity} to $(B,C,A)$ and to $(C,A,B)$ and adding, one obtains a representation of $16(\fro A^4+\fro B^4+\fro C^4)E$ of the same kind, because $E$ is invariant under cyclic permutations.

\emph{Open questions.}
\begin{enumerate}
\item Characterise the triples with equality in \eqref{eq:main}. Remark~\ref{rem:slice} does this for traceless matrices of order two. In general, by Proposition~\ref{prop:jets}(a), equality with $B\ne0$ forces all evaluation vectors of $X$ and of its images under $\G$ into the spaces $\mathcal K_\lambda=\ker V_\lambda^\T$ of the witness; we have not derived a classification from this.
\item Find a proof of \eqref{eq:main} that can be followed without a computer.
\end{enumerate}

\section*{Acknowledgements}
The authors used AI-assisted tools, including OpenAI Codex, to support mathematical exploration, code development, preparation of the Lean formalisation, and manuscript drafting and editing. The authors take full responsibility for the mathematical arguments, computational verification, and final content of this paper.

\appendix
\section{Exact conventions}\label{app:conventions}

This appendix fixes the conventions needed to reconstruct, from the text, every object entering Proposition~\ref{prop:verification} other than the entries of $V_\lambda$ and $M_\lambda$.

\subsection{Seminormal form}\label{app:seminormal}
Let $\lambda$ be a partition of $r\ge1$. A standard tableau $T$ of shape $\lambda$ is described by the sequence $(\rho_T(1),\dots,\rho_T(r))$, where $\rho_T(k)$ is the row containing $k$, rows being numbered from the top. The standard tableaux are ordered lexicographically by these sequences; the first tableau $T_0$ is the one filled row by row. They index the coordinates $1,\dots,d_\lambda$ in this order. The \emph{content} of $k$ in $T$ is $c_T(k)=(\text{column of }k)-(\text{row of }k)$, and we write $\Delta=\Delta_T(k)=c_T(k+1)-c_T(k)$, a nonzero integer. If $k$ and $k+1$ lie neither in the same row nor in the same column of $T$, exchanging them gives a standard tableau $T'$, and $\Delta_{T'}(k)=-\Delta_T(k)$.

The matrix $g_k=g^\lambda_k$ is given by its columns: with $(e_T)$ the standard basis,
\[
g_ke_T=\begin{cases}
e_T&\text{if $k,k+1$ lie in the same row of $T$ ($\Delta=1$)},\\
-e_T&\text{if $k,k+1$ lie in the same column of $T$ ($\Delta=-1$)},\\
\Delta^{-1}e_T+(1-\Delta^{-2})\,e_{T'}&\text{otherwise, if }\Delta>0,\\
\Delta^{-1}e_T+e_{T'}&\text{otherwise, if }\Delta<0.
\end{cases}
\]
The diagonal matrix $H_\lambda=\diag(h_T)$ is determined by $h_{T_0}=1$ and $h_{T'}=(1-\Delta_T(k)^{-2})\,h_T$ whenever $T'$ arises from $T$ as above with $\Delta_T(k)>0$. For $r=0$ there is one block with $d=1$, no generators, and $H=(1)$.

With these conventions the invariant inner product has the matrix $H_\lambda^{-1}$, as in \eqref{eq:invariant}, while the coefficients \eqref{eq:P} involve $\rho_\lambda(\tau)H_\lambda$. Permutations are multiplied by $(\sigma\tau)(k)=\sigma(\tau(k))$ and $\rho_\lambda(\sigma\tau)=\rho_\lambda(\sigma)\rho_\lambda(\tau)$.

\subsection{Coordinates of a block}
The rows of $V_\lambda$, and the rows and columns of $P_\lambda$, are indexed by the pairs $(a,T)$ of a feature $F^{(r)}_a$, in the order of Definition~\ref{def:list}, and a standard tableau $T$ of shape $\lambda$, in the order just described; the pairs are ordered lexicographically, $a$ first. The free ports of a feature are ordered increasingly, as in \eqref{eq:monomial}, and $\tau\in\Sg_r$ acts on the positions $1,\dots,r$ of this ordered list by \eqref{eq:action}.

\subsection{Encoding of the data}\label{app:data}
For each block the data specify the set of pivot row indices of $V_\lambda$, the others being free; the columns of $V_\lambda$ correspond to the free indices in increasing order; the row of a free index is the corresponding unit vector; and the nonzero entries of the pivot rows are listed as rational numbers. The matrix $M_\lambda$ is given by its $m_\lambda^2$ entries in row-major order, each as a quotient of two integers. The data are available at \repourl.


\begin{thebibliography}{99}
\bibitem{Audenaert2010}
K. M. R. Audenaert,
Variance bounds, with an application to norm bounds for commutators,
\emph{Linear Algebra and its Applications} \textbf{432} (2010), 1126--1143.

\bibitem{BW2005}
A. B\"ottcher and D. Wenzel,
How big can the commutator of two matrices be and how big is it typically?,
\emph{Linear Algebra and its Applications} \textbf{403} (2005), 216--228.

\bibitem{BW2008}
A. B\"ottcher and D. Wenzel,
The Frobenius norm and the commutator,
\emph{Linear Algebra and its Applications} \textbf{429} (2008), 1864--1885.

\bibitem{ChengJinVong2015}
C.-M. Cheng, X.-Q. Jin and S.-W. Vong,
A survey on the B\"ottcher--Wenzel conjecture and related problems,
\emph{Operators and Matrices} \textbf{9} (2015), 659--673.

\bibitem{GatermannParrilo2004}
K. Gatermann and P. A. Parrilo,
Symmetry groups, semidefinite programs, and sums of squares,
\emph{Journal of Pure and Applied Algebra} \textbf{192} (2004), 95--128.

\bibitem{KlepMagronVolcic2022}
I. Klep, V. Magron and J. Vol\v{c}i\v{c},
Optimization over trace polynomials,
\emph{Annales Henri Poincar\'e} \textbf{23} (2022), 67--100.

\bibitem{Laszlo2007}
L. L\'aszl\'o,
Proof of B\"ottcher and Wenzel's conjecture on commutator norms for 3-by-3 matrices,
\emph{Linear Algebra and its Applications} \textbf{422} (2007), 659--663.

\bibitem{Laszlo2022}
L. L\'aszl\'o,
A norm inequality for three matrices,
\emph{Electronic Journal of Linear Algebra} \textbf{38} (2022), 221--226.

\bibitem{LiWang2026}
N. Li and F. Wang,
On a norm inequality for three $2\times2$ matrices with one normal factor,
\emph{Mathematics} \textbf{14} (2026), 1548.

\bibitem{Lu2011}
Z. Lu,
Normal scalar curvature conjecture and its applications,
\emph{Journal of Functional Analysis} \textbf{261} (2011), 1284--1308.

\bibitem{Mathlib2020}
The mathlib Community,
The Lean mathematical library,
in: \emph{Proceedings of the 9th ACM SIGPLAN International Conference on Certified Programs and Proofs (CPP 2020)}, ACM, 2020, 367--381.

\bibitem{deMouraUllrich2021}
L. de Moura and S. Ullrich,
The Lean 4 theorem prover and programming language,
in: \emph{Automated Deduction -- CADE 28}, Lecture Notes in Computer Science \textbf{12699}, Springer, 2021, 625--635.

\bibitem{PeyrlParrilo2008}
H. Peyrl and P. A. Parrilo,
Computing sum of squares decompositions with rational coefficients,
\emph{Theoretical Computer Science} \textbf{409} (2008), 269--281.

\bibitem{Procesi1976}
C. Procesi,
The invariant theory of $n\times n$ matrices,
\emph{Advances in Mathematics} \textbf{19} (1976), 306--381.

\bibitem{VongJin2008}
S.-W. Vong and X.-Q. Jin,
Proof of B\"ottcher and Wenzel's conjecture,
\emph{Operators and Matrices} \textbf{2} (2008), 435--442.

\bibitem{Wang2023}
F. Wang,
A norm inequality for three real matrices,
\emph{Operators and Matrices} \textbf{17} (2023), 823--833.

\end{thebibliography}
\end{document}